\documentclass{amsart}

\usepackage{geometry}
\usepackage{amsmath}
\usepackage{amssymb}
\usepackage{mathrsfs}
\usepackage{MnSymbol}
\usepackage{graphicx}
\usepackage{float}
\usepackage{amsthm}
\usepackage{tikz-cd}
\usepackage{cancel}
\usepackage{dynkin-diagrams}
\usepackage{hyperref}
\usepackage{tikz}
\usepackage[utf8]{inputenc}

\title{Hyperbolicity thresholds for hypersurfaces in rational homogeneous spaces of Picard number one}
\author{Minseong Kwon}
\address{Morningside Center of Mathematics, Academy of Mathematics and Systems Science, Chinese Academy of Sciences, Beijing 100190, China}
\email{minseong@amss.ac.cn}

\author{Haesong Seo}
\address{The Research Institute of Basic Sciences, Seoul National University, 1, Gwanak-ro, Gwanak-gu, Seoul 08826, Republic of Korea}
\email{hss1721@snu.ac.kr}
\date{\today}

\subjclass[2020]{32Q45, 14J70, 14M17} 
\keywords{algebraic hyperbolicity, very general hypersurface, rational homogeneous space}

\def\Aut{\operatorname{Aut}}

\def\GL{\operatorname{GL}}

\def\Sp{\operatorname{Sp}}

\def\Hom{\operatorname{Hom}}
\def\Pic{\operatorname{Pic}}

\def\Lie{\operatorname{Lie}}
\def\im{\operatorname{im}}
\def\Stab{\operatorname{Stab}}

\def\Ann{\operatorname{Ann}}

\newtheorem{theorem}{Theorem}[section]
\newtheorem{corollary}[theorem]{Corollary}
\newtheorem{lemma}[theorem]{Lemma}
\newtheorem{proposition}[theorem]{Proposition}
\newtheorem{claim}[theorem]{Claim}

\theoremstyle{definition}
\newtheorem{definition}[theorem]{Definition}
\newtheorem{assumption}[theorem]{Assumption}

\newtheorem{example}[theorem]{Example}

\newtheorem{remark}[theorem]{Remark}
\newtheorem{conjecture}[theorem]{Conjecture}
\newtheorem{problem}[theorem]{Problem}
\newtheorem{setup}[theorem]{Setup}

\def\BigRoman{\uppercase\expandafter{\romannumeral\number\count 255}}
\def\Romannumeral{\afterassignment\BigRoman\count255=}
\DeclareMathAlphabet{\mathpzc}{OT1}{pzc}{m}{it}

\def \CC {\mathbb{C}}

\def \PP {\mathbb{P}}

\def \ZZ {\mathbb{Z}}

\def \Acal {\mathcal{A}}

\def \Dcal {\mathcal{D}}

\def \Hcal {\mathcal{H}}
\def \Ical {\mathcal{I}}

\def \Ocal {\mathcal{O}}

\def \Scal {\mathcal{S}}

\def \Wcal {\mathcal{W}}

\def \Ycal {\mathcal{Y}}

\def \gfr {\mathfrak{g}}

\def \hbar {\bar{h}}

\def \Pbf {\mathbf{P}}

\begin{document}
    
\begin{abstract}
    Let $X$ be a rational homogeneous space of Picard number one with $\dim X \ge 5$.
    Denote by $F_{1}(X)$ the Hilbert scheme of lines on $X$ in the minimal embedding.
    We prove that very general hypersurfaces of degree $d$ in $X$ are Demailly hyperbolic if and only if $d \ge \dim F_{1}(X)$, provided that $X = \Aut^{0}(X)/P$ where $P$ is a maximal parabolic subgroup associated to a long simple root.
    The same result holds for the Lang hyperbolicity.
    This applies to all $X$ but $\Sp_{2r}/P_{i}$ ($2 \le i \le r-1$) and $F_{4}/P_{i}$ ($i=3,\,4$).
\end{abstract}

\maketitle

\section{Introduction}

In complex geometry, various notions of hyperbolicity have been introduced to capture the behavior of complex manifolds of negative curvature, and that of algebraic varieties of general type.
We begin with \textit{Brody hyperbolicity}: a compact complex manifold $S$ is said to be Brody hyperbolic if $S$ does not admit any nonconstant entire curve $\CC \rightarrow S$.
It follows from the Brody lemma that, thanks to the compactness of $S$, $S$ is Brody hyperbolic if and only if it is \emph{Kobayashi hyperbolic}, i.e., the Kobayashi pseudo-metric associated to $S$ is a metric.

Our primary interest lies in hyperbolicity of projective manifolds.
We have two notions of algebraic hyperbolicity, which have been studied in the literature as algebro-geometric analogues of Brody/Kobayashi hyperbolicity: Demailly hyperbolicity and Lang hyperbolicity.

\begin{definition}
    Let $S$ be a projective manifold.
    \begin{enumerate}
        \item We say that $S$ is \emph{Demailly hyperbolic}\footnote{Following Demailly \cite{Demailly97}, this notion is often called algebraic hyperbolicity in the literature. We use the term Demailly hyperbolicity for this notion.} if there exists an ample line bundle $A$ on $S$ and a positive real number $\epsilon$ such that for any complete integral curve $C$ on $S$, the genus $g(C^{nor})$ of the normalization $C^{nor}$ satisfies
        \[
            2g(C^{nor})-2 \ge \epsilon \deg_{C}A.
        \]
        \item We say that $S$ is \emph{Lang hyperbolic} if any closed subvariety $Z$ of $S$ is of general type, in the sense that $Z$ admits a desingularization $Z' \rightarrow Z$ such that $Z'$ is of general type.
    \end{enumerate}
\end{definition}

Observe that whenever $S$ is Demailly or Lang hyperbolic, $S$ contains neither rational nor elliptic curves, just as a Brody/Kobayashi hyperbolic manifold does not.
In fact, it is expected that all of the four concepts of hyperbolicity coincide:

\begin{conjecture}\label{conj:hyperbolicity}
    Let $S$ be a projective manifold.
    Then the following are equivalent:
    \begin{enumerate}
        \item\label{conj:hyperbolicity:Brody} $S$ is Brody/Kobayashi hyperbolic.
        \item\label{conj:hyperbolicity:Demailly} $S$ is Demailly hyperbolic.
        \item\label{conj:hyperbolicity:Lang} $S$ is Lang hyperbolic.
    \end{enumerate}
\end{conjecture}

Demailly \cite{Demailly97} shows that (\ref{conj:hyperbolicity:Brody}) implies (\ref{conj:hyperbolicity:Demailly}) and then asks the converse.
Demailly's conjecture is widely open, except for some special cases, e.g., when $S$ is a subvariety of an abelian variety (see \cite{Caucci26}).
The equivalence between (\ref{conj:hyperbolicity:Brody}) and (\ref{conj:hyperbolicity:Lang}) is conjectured by Lang \cite{Lang86}, and a proof of the implication of (\ref{conj:hyperbolicity:Lang}) from (\ref{conj:hyperbolicity:Brody}) is recently announced by Qin--Tian \cite{QT2026}.
The converse direction, i.e., the implication of (\ref{conj:hyperbolicity:Brody}) from (\ref{conj:hyperbolicity:Lang}), is known in a limited setting, e.g., for surfaces of general type with big cotangent bundle by McQuillan \cite{McQuillan98} and with irregularity at least two by Lu \cite{Lu10}.

From the point of view of Conjecture~\ref{conj:hyperbolicity}, we focus on the two notions of algebraic hyperbolicity, that is, Demailly hyperbolicity and Lang hyperbolicity.
In principle, given a projective manifold $X$, very general hypersurfaces $S$ of sufficiently high degree in $X$ are algebraically hyperbolic.
This leads us to the following algebro-geometric problem:

\begin{problem}[Algebraic Kobayashi Problem]\label{Problem:Kobayashi}
    Let $X$ be a projective manifold of dimension at least two and $L$ an ample line bundle of $X$.
    Find the smallest integer $d_{0}>0$ such that for any integer $d \ge d_{0}$, very general elements $S$ of the linear system $|L^{\otimes d}|$ are algebraically hyperbolic.
    Here, one may ask $d_{0}$ for Demailly hyperbolicity and for Lang hyperbolicity separately.
\end{problem}

The existence of the integer $d_{0}$ in Problem~\ref{Problem:Kobayashi} is well-known: see Brotbek \cite{Brotbek2017} (resp. Ein \cite{Ein1988, Ein1991}) for Demailly hyperbolicity (resp. Lang hyperbolicity).
Determining the lowest degree bound $d_{0}$, however, is substantially more difficult.

Problem~\ref{Problem:Kobayashi} is first suggested by Kobayashi \cite{Kobayashi70} (for Brody/Kobayashi hyperbolicity) in the case where $X$ is the projective space.
When $X=\PP^{n}$ and $L = \Ocal_{\PP^{n}}(1)$, there have been several results.
\begin{itemize}
    \item Clemens~\cite{Clemens1986}, Ein~\cite{Ein1988, Ein1991}, Voisin~\cite{Voisin1996, Voisin1998}, Pacienza~\cite{Pacienza2003}, and Clemens--Ran~\cite{CR2004} prove that a very general hypersurface $S$ of degree $d$ is Lang hyperbolic, provided that either $d \ge 2n-1$ and $n \ge 3$, or $d \ge 2n-2$ and $n \ge 6$.
    This gives the answer to Problem~\ref{Problem:Kobayashi} for Lang hyperbolicity when $n\ge 6$.
    \item Later, Coskun--Riedl~\cite{CR2019} and Yeong~\cite{Yeong2022} prove that $S$ is Demailly hyperbolic if $d \ge 2n-1$ and $n \ge 3$, or if $d \ge 2n-2$ and $n \ge 5$.
    Together with the earlier results of Ein~\cite{Ein1988, Ein1991} and Voisin~\cite{Voisin1996, Voisin1998}, their results give the answer to Problem~\ref{Problem:Kobayashi} for both Demailly and Lang hyperbolicity when $n\not=4$.
    \item In the case $n=4$, in a recent preprint, Lou--Zhao~\cite{LouZhao2026} announce that very general sextic hypersurfaces in $\PP^{4}$ are Demailly hyperbolic.
    \item For progress on algebraic hyperbolicity of complete intersections in $\PP^{n}$, interested readers can refer to Ein~\cite{Ein1988, Ein1991} and Bastianelli--Pacienza~\cite{BaPa2026}.
\end{itemize}

The projective space is in particular a rational homogeneous space, and the transitive group action on the projective space plays an important role in the study of Problem~\ref{Problem:Kobayashi}.
Moreover, as noticed by Coskun--Riedl \cite{CR2019, CR2023}, many techniques can be generalized to the setup of homogeneous varieties, and hence it is natural to study Problem~\ref{Problem:Kobayashi} in the setup of rational homogeneous spaces.
To be precise, let us fix notations.

\begin{setup} \label{setup:G/P}
    Let $X$ be a rational homogeneous space of Picard number one with dimension $n$.
    Denote by $\Ocal_{X}(1)$ the ample Picard generator of $X$, and by $c_{1}(X)$ the Fano index of $X$, that is, $K^{-1}_{X} \simeq \Ocal_{X}(c_{1}(X))$.
    Let $V \coloneqq H^{0}(X,\, \Ocal_{X}(1))^{\vee}$, and write $X = G/P$ where $G$ is a connected simple Lie group and $P$ is a maximal parabolic subgroup associated to a simple root $\alpha_{i}$.
    Let $d$ be a positive integer, and $S$ a very general element of the linear system $|\Ocal_{X}(d)|$.
\end{setup}

Recall that ample line bundles on rational homogeneous spaces are very ample.
Thus in Setup~\ref{setup:G/P}, $S$ is a very general hypersurface of degree $d$ in $X$ with respect to the minimal embedding $X \subset \Pbf(V)$.

We recall two known results on Problem~\ref{Problem:Kobayashi} in Setup~\ref{setup:G/P} (though the machinery of Coskun--Riedl~\cite{CR2019} works in a more general setup of almost homogeneous varieties: cf. Coskun--Riedl~\cite{CR2023}, Mioranci~\cite{Mioranci2023}, Kwon--Seo~\cite{KwonSeo2026} and the references therein).
The first one is a result of Mioranci \cite{Mioranci2023} on Demailly hyperbolicity.

\begin{theorem}[Picard rank one case of Mioranci~{\cite[Theorems~1.4 and 4.2]{Mioranci2023}}] \label{thm: Mioranci result}
    In Setup~\ref{setup:G/P}, assume that $n \ge 4$.
    Then the following hold:
    \begin{itemize}
        \item If $d > n + c_1(X) - 3$, then $S$ is Demailly hyperbolic.
        \item If $d \ge n + c_1(X) - 3$, then $S$ does not contain a line.
        \item If $d < n + c_1(X) - 3$, then $S$ contains lines, and hence neither Demailly nor Lang hyperbolic.
    \end{itemize}
\end{theorem}

In other words, when $n \ge 4$, the integer $d_{0}$ in Problem~\ref{Problem:Kobayashi} for Demailly hyperbolicity is at least $\dim F_1(X) = n + c_{1}(X) - 3$, where $F_1(X)$ is the Hilbert scheme of lines on $X$ in the minimal embedding $\Pbf(V)$.
It is worth mentioning that in the last item, the existence of lines is obtained by computing the intersection number of $F_{1}(X)$ with some algebraic cycle.
See \cite[Proof of Theorem~4.2]{Mioranci2023} for details.

On the side of Lang hyperbolicity, a result of Abe~\cite{Abe2024} is known:

\begin{theorem}[Corollary of Abe~{\cite[Corollary~3.2]{Abe2024}}] \label{thm: Abe result}
    In Setup~\ref{setup:G/P}, assume that $n \ge 6$, and that $\alpha_{i}$ is a long root.
    If $d \ge n + c_{1}(X) - 3$, then $S$ is Lang hyperbolic. 
\end{theorem}

As a consequence, when $n \ge 6$ and $\alpha_i$ is long, the integer $d_{0}$ in Problem~\ref{Problem:Kobayashi} for Lang hyperbolicity is $n + c_{1}(X) - 3$.
Here, recall that $\alpha_{i}$ is long if and only if the natural $G$-action on $F_{1}(X)$ is transitive (cf. Landsberg--Manivel~\cite[Theorem~4.3]{LM03}), and the latter is significantly used in the proof of Theorem~\ref{thm: Abe result}.
Nonetheless, this condition is not so restrictive (see Remark~\ref{rmk:long root condition} below).

In this paper, we study Problem~\ref{Problem:Kobayashi} for both Demailly and Lang hyperbolicity in Setup~\ref{setup:G/P}.
Our goal is to prove the following main theorem:

\begin{theorem} \label{thm: main theorem}
    In Setup~\ref{setup:G/P}, assume that $n \ge 5$, and that $\alpha_{i}$ is a long root.
    If $d \ge n + c_{1}(X) - 3$, then $S$ is both Demailly and Lang hyperbolic.
\end{theorem}

\begin{remark} \label{rmk:long root condition}
The assumption that $\alpha_{i}$ is a long root is not a restrictive condition.
In fact, once we take $G$ to be $\Aut^{0}(X)$, this condition always holds with only two types of exceptions: the symplectic Grassmannian $\text{IG}(i,\,\CC^{2r}) = \Sp_{2r}/P_{i}$ with $1 < i < r$ and $F_{4}$-varieties $F_{4}/P_{i}$ with $i=3,\,4$ (see Table~\ref{table:DynkinDiagram} for the notation).
For example, Theorem~\ref{thm: main theorem} applies if $X$ is one of the irreducible Hermitian symmetric spaces (also known as cominuscule varieties), the adjoint varieties, and the orthogonal Grassmannians.
\end{remark}

\begin{example}
    When $X = \PP^{n}$ with $n \ge 5$, we have $n+c_{1}(X)-3 = 2n-2$, recovering the aforementioned degree bound.
\end{example}

Let us compare Theorem~\ref{thm: main theorem} with the results of Mioranci and of Abe.
For Demailly hyperbolicity, compared to Theorem~\ref{thm: Mioranci result}, Theorem~\ref{thm: main theorem} also covers a very general hypersurface $S$ of degree $d = n+c_{1}(X)-3$, under the additional hypotheses of the dimension bound $n \ge 5$ and the length condition for $\alpha_{i}$.
For Lang hyperbolicity, our contribution is the case $n = 5$ which is not covered in Theroem~\ref{thm: Abe result}.
Together with Theorems~\ref{thm: Mioranci result} and~\ref{thm: Abe result}, Theorem~\ref{thm: main theorem} yields the equivalence of (\ref{conj:hyperbolicity:Demailly}) and (\ref{conj:hyperbolicity:Lang}) in Problem~\ref{Problem:Kobayashi} under the assumption of Theorem~\ref{thm: main theorem}:
\begin{corollary}
    In Setup~\ref{setup:G/P}, assume that $n \ge 5$, and that $\alpha_{i}$ is a long root.
    Then the following are equivalent:
    \begin{enumerate}
        \item $S$ is Demailly hyperbolic.
        \item $S$ is Lang hyperbolic.
        \item $d \ge n + c_{1}(X)-3$.
    \end{enumerate}
\end{corollary}

The proof of Theorem~\ref{thm: main theorem} is based on the machinery of Voisin~\cite{Voisin1996, Voisin1998} and Coskun--Riedl~\cite{CR2019, CR2023}.
In the proof, we mainly consider Demailly hyperbolicity: Lang hyperbolicity is obtained as a byproduct, combined with the result of Abe~\cite{Abe2024}.
To prove Demailly hyperbolicity of $S$, especially when $d=n+c_{1}(X)-3$, the key step is to prove that there is only one curve $C\subset S$ satisfying $\deg C>d\cdot (2g(C^{nor})-2)$, and that the curve is of general type (cf. Proof of Theorem~\ref{thm: main theorem}, Section~\ref{sec: hyperbolicity results}).
This is done by studying the so-called \emph{1-osculation locus} of $S$ (cf. Theorem~\ref{thm: Y lies in osculation locus}) and the {\lq canonical line\rq} associated to each point in $C \subset S$ (cf. Section~\ref{subsec: multiplication maps}), introduced by Voisin~\cite{Voisin1998}.
Here, a technical difficulty is to choose nice homogeneous coordinates in the ambient projective space $\Pbf (V)$ that are compatible with the infinitesimal behavior of the canonical line under the $G$-action.
To this end, by using the assumption that $\alpha_{i}$ is long, or equivalently, that $F_{1}(X)$ is $G$-homogeneous, we reduce the problem to the case of a special line on $X$ (cf. Theorem~\ref{thm: good basis relative to a line}).

This paper is organized in the reverse order of the proof.
After a brief review on the geometry of rational homogeneous spaces in Section~\ref{sec: RHS}, we show that the above nice coordinates exist if and only if $\alpha_{i}$ is a long root in Section~\ref{sec:Hilbert scheme of lines} (see Theorem~\ref{thm: good basis relative to a line}).
Next in Section~\ref{sec: hyperbolicity results}, we recall the notion of canonical line, and the statement on the `1-osculation locus' will be given in Theorem~\ref{thm: Y lies in osculation locus}.
The proof of Theorem~\ref{thm: main theorem} will be given at the end of Section~\ref{sec: hyperbolicity results}.
In the appendix, we collect numerical data associated to $X$, including the value of the degree bound $n+c_{1}(X)-3$ (see Tables~\ref{table:X=G/P}).

\subsection*{Conventions}
    Our base field is $\CC$, the field of complex numbers.
    A variety means an integral separated scheme of finite type over $\CC$.
    Given a vector space/bundle $V$, $\Pbf(V)$ (resp. $\PP(V)$) denotes the space of one dimensional subspaces of $V$ (resp. one dimensional quotients of $V$).
    Given an algebraic group $H$, its Lie algebra is denoted by $\Lie(H)$.
    For simple roots of a simple Lie algebra, we use the {\lq Bourbaki\rq} notation \cite{bourbaki02}.

\subsection*{Acknowledgments}

M.~Kwon was supported by Morningside Center of Mathematics, Chinese Academy of Sciences, and by Beijing Postdoctoral Research Foundation.
H.~Seo was supported by the National Research Foundation of Korea (NRF) grant funded by the Korea government (MSIT) (RS-2025-00564460).

\subsection*{AI disclosure}

During the preparation of this manuscript, the authors used gpt-6.2-sol exclusively to check grammar, improve readability, and search for references.
No AI tools were used to generate mathematical content or proofs.
The authors take full responsibility for the contents of this manuscript, including its mathematical arguments and references.

\section{Geometry of rational homogeneous spaces} \label{sec: RHS}

\subsection{Preliminaries} \label{ssec:RHS:Preliminarlies}

We recall well-known facts on rational homogeneous spaces and fix notations. Our main reference is \cite{Akbook}.
Let $\gfr$ be a simple Lie algebra, and $G$ the simply connected Lie group with $\Lie(G)=\gfr$.
Choose a Borel subgroup $B$ of $G$, and a maximal torus $T \subset B$.
The rank of $\gfr$ is denoted by $r$, i.e., $r = \dim T$.
Let $P$ be a maximal parabolic subgroup of $G$ containing $B$.
Then $G/P$ is a rational homogeneous space of Picard number one.
Conversely, any rational homogeneous space of Picard number one is of the form $G/P$.

Let $R$ be the set of roots of $\gfr$ with respect to $T$.
We denote by $R^{+}$ the set of positive roots with respect to $B$, and by $R^{-} \coloneqq R \setminus R^{+}$ the set of negative roots.
The set of simple roots is denoted by $S \coloneqq \{\alpha_{1}, \,\ldots,\, \alpha_{r}\}$ (indexed as in Table~\ref{table:DynkinDiagram}, Appendix~\ref{section: Appendix}), and the set of fundamental weights is denoted by $\Pi$.
For $\alpha_{j} \in S$, the corresponding fundamental weight is written as $\pi_{j} \in \Pi$, that is, the Cartan number $\langle \pi_{j}\,|\,\beta \rangle$ for $\beta \in S$ is 1 if $\beta = \alpha_{j}$ and 0 otherwise.
There is a unique simple root $\alpha_{i}$ that is not a root of $P$, which defines a one-to-one correspondence between $S$ and the set of maximal parabolic subgroups containing $B$.

Let $V\coloneqq V_{i}$ be the $i$-th fundamental representation of $G$, i.e., the irreducible $G$-representation with the highest weight $\pi_{i}$.
A nonzero highest weight vector is denoted by $v_{\pi_{i}} \in V$.
Then $X$ is isomorphic to the unique closed $G$-orbit $G.[v_{\pi_{i}}]$ in the projective representation $\Pbf(V)$.
Put $\Ocal_{X}(1) \coloneqq \Ocal_{\Pbf(V)}(1)|_{X}$, so that $\Pic(X) \simeq \ZZ [\Ocal_{X}(1)]$.
\begin{remark} \label{rem: syzygy property}
    In Section~\ref{sec: hyperbolicity results}, we frequently use the following two well-known facts:
    \begin{enumerate}
        \item In $\Pbf(V)$, $X$ is defined by quadrics (cf. \cite{Lichtenstein1982}).
        \item In $\Pbf(V)$, $X$ is projectively normal, that is, the restriction map
        \[
            H^{0}(\Pbf(V),\, \Ocal_{\Pbf(V)}(m)) \rightarrow H^{0}(X,\, \Ocal_{X}(m))
        \]
        is surjective for any integer $m \ge 0$.
        This is an easy consequence of the Borel--Weil--Bott theorem (cf. \cite[Theorem, \S4.3]{Akbook}).
    \end{enumerate}
    In fact, the above facts hold true for any closed orbit in a projective representation of a linear algebraic group.
\end{remark}
The index of $X$ as a Fano manifold is denoted by $c_{1}(X)$, i.e., $K^{-1}_{X} \simeq \Ocal_{X}(c_{1}(X))$.
The value of $c_{1}(X)$ is well-known (cf. Table~\ref{table:X=G/P}, Appendix~\ref{section: Appendix}).
As a corollary, one can deduce the inequality in Corollary~\ref{coro: c1 inequality} below.
To state the result, we introduce the following notations:
\[
    R^{+}_{i} \coloneqq \{\alpha \in R^{+} : \langle \pi_{i}\,|\,\alpha \rangle = 0,\, \langle \alpha\,|\, \alpha_{i} \rangle < 0\},
\]
and
\[
    k_{i} \coloneqq |R^{+}_{i}|.
\]
\begin{corollary} \label{coro: c1 inequality}
    We have
    \[
        c_{1}(X)-2 \ge k_{i},
    \]
    and the equality holds if and only if $\alpha_{i}$ is a long root of $\gfr$.
\end{corollary}

In Remark~\ref{rmk: classification free proof of c1 inequality}, we introduce another proof of the above (in)equality, without using the classification of simple Lie algebras.

\subsection{Lines on rational homogeneous spaces}

Let $X'$ be a closed subvariety of a projective space $\PP$.
Define $F_{1}(X' \subset \PP)$ as the Hilbert scheme of lines on $X'$ with respect to the embedding $X' \subset \PP$, i.e., $F_{1}(X' \subset \PP) \coloneqq \text{Hilb}_{t+1}(X' \subset \PP)$.
When the embedding is clear in the context, we shall write $F_{1}(X') \coloneqq F_{1}(X' \subset \PP)$.

\begin{remark}
    The reduced scheme associated to $F_{1}(X' \subset \PP)$ coincides with the so-called Fano variety of lines on $X' \subset \PP$.
    For this reason, $F_{1}(X' \subset \PP)$ is often called the Fano scheme of lines on $X' \subset \PP$, which justifies the notation.
\end{remark}

It is known that on a smooth projective variety, rational curves passing through very general points represent smooth points in the Hilbert scheme (cf. \cite[Theorem~II.3.11]{Kollarbook}).
In particular, if $X'$ is homogeneous under the action of $\Stab_{\Aut(\PP)}(X')$, then $F_{1}(X' \subset \PP)$ is smooth (possibly empty or disconnected).
To describe he structure of $F_{1}(X) = F_{1}(X \subset \Pbf(V))$ for $X=G/P$, define $N(\alpha_{i}) \coloneqq \{\alpha_{j} \in S: \langle \alpha_{i}\,| \, \alpha_{j} \rangle < 0\}$, the set of neighbors of $\alpha_{i}$ in the Dynkin diagram of $\gfr$. 

\begin{theorem}[{\cite[Theorem~4.3]{LM03}}] \label{thm: Landsberg-Manivel}
    Under the natural $G$-action, $F_{1}(X)$ is a smooth irreducible $G$-variety consisting of at most two $G$-orbits, and it is $G$-homogeneous if and only if $\alpha_{i}$ is a long root.
    In any case, the unique closed $G$-orbit of $F_{1}(X)$ is isomorphic to $G/P_{N(\alpha_{i})}$.
        Furthermore, if a line $l$ on $X$ represents a point in the unique closed $G$-orbit of $F_{1}(X)$, then $l$ is homogeneous under the action of $\Stab_{G}(l)$.
\end{theorem}

We shall need information on lines passing through the point $[v_{\pi_{i}}]$ in $X$.
To this end, we introduce the following notation.
\begin{definition}
    Let $X'$ be a closed subvariety of a projective space $\PP$, and $x \in X'$ a smooth point.
    Define
    \[
        F_{1}(X',\,x) \coloneqq \{[T_{l,\,x}] \in \Pbf(T_{X',\,x}) : \text{$l$ is a line on $X'$ passing through $x$}\}.
    \]
    Note that $F_{1}(X',\,x)$ is a closed subset of $\Pbf(T_{X',\,x})$.
\end{definition}

\begin{remark} \label{rmk: classification free proof of c1 inequality}
    We provide a proof of Corollary~\ref{coro: c1 inequality} without using the classification of simple Lie algebras.
    Indeed, by \cite[Theorem~4.3]{LM03}, $F_{1}(X,\, [v_{\pi_{i}}])$ is irreducible, and the natural $P$-action on $F_{1}(X,\, [v_{\pi_{i}}])$ has at most two orbits.
    It is $P$-homogeneous if and only if $\alpha_{i}$ is long.
    Furthermore, the unique closed $P$-orbit, say $O_{i}$, is isomorphic to the unique closed $P^{ss}$-orbit in $\Pbf(V')$ where $P^{ss}$ is the semisimple part of $P$ and $V'$ is the irreducible $P^{ss}$-representation of highest weight $-\alpha_{i}$.
    This shows that $\dim O_{i}$ is the number of negative roots of $P$ that are not orthogonal to $-\alpha_{i}$, and
    \begin{equation} \label{eqn1:rmk: classification free proof of c1 inequality}
        \dim O_{i} = k_{i}.
    \end{equation} 
    On the other hand, since $\dim F_{1}(X,\, [v_{\pi_{i}}]) = c_{1}(X) - 2$ (cf. \cite[Theorem~II.1.7]{Kollarbook} or \cite[Theorem~1.3]{VMRT}), we have
    \begin{equation} \label{eqn2:rmk: classification free proof of c1 inequality}
        \dim O_{i} \le \dim F_{1}(X,\,[v_{\pi_{i}}]) = c_{1}(X) - 2
    \end{equation}
    and the equality holds if and only if $\alpha_{i}$ is long.
    Combining the equations (\ref{eqn1:rmk: classification free proof of c1 inequality}) and (\ref{eqn2:rmk: classification free proof of c1 inequality}), we get Corollary~\ref{coro: c1 inequality}.
\end{remark}

\section{Infinitesimal behavior of equations of lines}
\label{sec:Hilbert scheme of lines}

We keep the notations of Section~\ref{sec: RHS}, which are consistent with Setup~\ref{setup:G/P}.
The goal of this section is to prove the following theorem.

\begin{theorem} \label{thm: good basis relative to a line}
    Assume that $\dim X \ge 2$ (and so $\dim V \ge 3$).
    Then the following two statements are equivalent:
    \begin{enumerate}
        \item\label{thm: good basis relative to a line:item 1} The simple root $\alpha_{i}$ is a long root of $G$.
        \item\label{thm: good basis relative to a line:item 2} For any point $p \in X$ and any line $l$ on $X$ passing through $p$, there exist $A_{1},\,\ldots,\, A_{c_{1}(X)} \in \gfr$ and a basis $\{w_{1},\,\ldots,\, w_{\dim V}\}$ of $V^{\vee}$ satisfying the following conditions:
        \begin{enumerate}
            \item The hyperplane $\Ann(p)$ in $V^{\vee}$ is spanned by $w_{2},\,\ldots,\, w_{\dim V}$,
            \item The hyperplane $\Ann(l)$ in $\Ann(p)$ is spanned by $w_{3},\,\ldots,\, w_{\dim V}$, and
            \item In the $\gfr$-representation $V^{\vee}$, for any $a \in \{1 ,\, \ldots,\, c_{1}(X)\}$ and $b \in \{1,\,\ldots,\, \dim V\}$, we have
            \[
                A_{a}.w_{b} \equiv \delta_{ab} w_{2} \mod \Ann(l).
            \]
            Here $\delta_{ab}$ stands for the Kronecker delta symbol.
        \end{enumerate}
    \end{enumerate}
\end{theorem}

It is convenient to reformulate the conditions in (\ref{thm: good basis relative to a line:item 2}).

\begin{definition} \label{defn: property Pk}
    Let $W_{1}$ be a vector space of dimension at least $3$.
    Let $W_{2}$ be a hyperplane in $W_{1}$, and let $W_{3}$ be a hyperplane in $W_{2}$.
    Let $H < \GL(W_{1})$ be a closed subgroup.
    For an integer $k$ satisfying $1 \le k \le \dim W_{1}$, we say that the quadruple $(W_{1}, \, W_{2},\, W_{3},\, H)$ satisfies the property (P$_{k}$) if there exist $A_{1},\,\ldots,\,A_{k} \in \Lie(H)$ and a basis $\{w_{1}, \ldots,\, w_{\dim W_{1}}\}$ of $W_{1}$ satisfying the following conditions:
    \begin{enumerate}
        \item\label{defn: property Pk: item 1} $W_{2} = \CC\langle w_{2},\,\ldots,\,w_{\dim W_{1}} \rangle$ and $W_{2} = \CC\langle w_{3},\,\ldots,\,w_{\dim W_{1}} \rangle$;
        \item\label{defn: property Pk: item 2} $A_{a}.w_{a} \in W_{2} \setminus W_{3}$ for all $a \in \{1,\,\ldots,\, k\}$; and
        \item\label{defn: property Pk: item 3} $A_{a}.w_{b} \in W_{3}$ for all $a \in \{1,\,\ldots,\,k\}$ and $b \in \{1,\,\ldots,\,\dim W_{1}\}$ with $a\not= b$.
    \end{enumerate}
\end{definition}

Observe that the property (P$_{k}$) implies (P$_{k'}$) for any $k' \in \{1,\,\ldots,\,k\}$.

\begin{remark} \label{remark: Pk iff good basis}
    The condition (\ref{thm: good basis relative to a line:item 2}) in Theorem~\ref{thm: good basis relative to a line} holds true if and only if for any point $p \in X$ and any line $l$ on $X$ through $p$, the quadruple $(V^{\vee},\, \Ann(p),\, \Ann(l),\, \im(G \rightarrow \GL(V^{\vee})))$ satisfies the property (P$_{c_{1}(X)}$).
    Here, notice that by the Kobayashi--Ochiai theorem \cite[Corollary of Theorem~1.1]{KO73}, we have $c_{1}(X) \le \dim X + 1 \le \dim V$.
\end{remark}

The following proposition will be used to show that (\ref{thm: good basis relative to a line:item 1}) implies (\ref{thm: good basis relative to a line:item 2}) in Theorem~\ref{thm: good basis relative to a line}.

\begin{proposition} \label{prop: hom F1 then good basis}
    Assume that the rank $r$ of $\gfr$ is at least 2.
    Let $p = [v_{\pi_{i}}] \in X$.
    Then the following hold.
    \begin{enumerate}
        \item The $T$-weight space
        \[
            V_{\pi_{i} - \alpha_{i}} \coloneqq \{v \in V : t.v = (\pi_{i} - \alpha_{i})(t) v, \quad \forall t \in T\}
        \]
        is of dimension 1.

        \item The line $l \coloneqq \Pbf(\CC \cdot v_{\pi_{i}} \oplus V_{\pi_{i} - \alpha_{i}})$ is contained in $X$.

        \item Recall the definition of $k_{i} = |R^{+}_{i}|$.
        Then the quadruple $(V^{\vee},\, \Ann(p),\, \Ann(l),\,\im(G \rightarrow \GL(V^{\vee})))$ satisfies the property (P$_{k_{i}+2}$). 
    \end{enumerate}
\end{proposition}
\begin{proof}
    The first two statements are standard.
    To show the last statement, recall the $T$-weight decompositions of $V$ and $V^{\vee}$:
    \[
        V = \bigoplus_{\pi \in W(V)} (V)_{\pi}, \quad V^{\vee} = \bigoplus_{\pi' \in W(V^{\vee})} (V^{\vee})_{\pi'}
    \]
    where $W(V)$ (resp. $W(V^{\vee})$) is the set of $T$-weights of $V$ (resp. $T$-weights of $V^{\vee}$).
    These are related as $W(V^{\vee}) = - W(V)$, and $-\pi_{i}$ is the lowest weight of $V^{\vee}$ (i.e., highest weight with respect to the Borel subgroup opposite to $B$).
    Furthermore, for the natural pairing $\langle -,\,-\rangle: V \times V^{\vee} \rightarrow \CC$, we have
    \[
        \langle V_{\pi},\, (V^{\vee})_{\pi'} \rangle \not=0 \quad \Leftrightarrow \quad \pi' = -\pi.
    \]
    It follows that
    \[
        \Ann(p) = \bigoplus_{\pi' \in W(V^{\vee}) \setminus \{- \pi_{i}\}} (V^{\vee})_{\pi'}
    \]
    and
    \[
        \Ann(l) = \bigoplus_{\pi' \in W(V^{\vee}) \setminus \{- \pi_{i},\, -(\pi_{i}-\alpha_{i})\}} (V^{\vee})_{\pi'}.
    \]

    To choose a suitable basis as in Definition~\ref{defn: property Pk}, we prove the following claim:

    \begin{claim} \label{claim: prop: hom F1 then good basis}
        For each $\alpha\in R^{+}_{i}$, we have $\alpha - (\pi_{i} - \alpha_{i}) \in W(V^{\vee})$. 
        Furthermore, for a nonzero root vector $A_{-\alpha} \in \gfr_{-\alpha}$, the image of the linear morphism
        \[
            V^{\vee} \rightarrow V^{\vee}, \quad w \mapsto A_{-\alpha}.w
        \]
        is contained in $\Ann(p)$.
        The image of its restriction
        \[
            \bigoplus_{\pi' \in W(V^{\vee}) \setminus \{\alpha - (\pi_{i} - \alpha_{i})\}} (V^{\vee})_{\pi'} \rightarrow V^{\vee}, \quad w \mapsto A_{-\alpha}.w
        \]
        is contained in $\Ann(l)$, while the map
        \[
            (V^{\vee})_{\alpha - (\pi_{i} - \alpha_{i})} \rightarrow (V^{\vee})_{- (\pi_{i} - \alpha_{i})}, \quad w \mapsto A_{-\alpha}.w
        \]
        is surjective.
    \end{claim}
    \begin{proof}[Proof of Claim~\ref{claim: prop: hom F1 then good basis}]
        Since $\alpha\not=\alpha_{i}$, $-\alpha - (\pi_{i} - \alpha_{i})$ is not a weight of $V^{\vee}$.
        Thus $\alpha - (\pi_{i} - \alpha_{i}) \in W(V^{\vee})$ if and only if $\langle - (\pi_{i} - \alpha_{i})\,|\, \alpha \rangle < 0$, which holds true by the assumption that $\alpha \in R^{+}_{i}$. 
        A similar argument shows that $\alpha - \pi_{i} \not \in W(V^{\vee})$, which implies the inclusion $A_{-\alpha}.V^{\vee} \subset \Ann(p)$.
        This in turn implies that $A_{-\alpha}.(V^{\vee})_{\pi'} \subset \Ann(l)$ for any $\pi' \not= \alpha - (\pi_{i} - \alpha_{i})$, and hence
        \[
            A_{-\alpha}.\left( \bigoplus_{\pi' \in W(V^{\vee}) \setminus \{\alpha - (\pi_{i} - \alpha_{i})\}} (V^{\vee})_{\pi'}\right) \subset \Ann(l).
        \]
        It remains to show that $A_{-\alpha}.(V^{\vee})_{\alpha - (\pi_{i} - \alpha_{i})} = (V^{\vee})_{- (\pi_{i} - \alpha_{i})}$.
        Since $(V^{\vee})_{- (\pi_{i} - \alpha_{i})}$ is of dimension 1, it is enough to show that $A_{-\alpha}.(V^{\vee})_{\alpha - (\pi_{i} - \alpha_{i})} \not=0$.
        To this end, we prove that the subspace $A_{\alpha}.(V^{\vee})_{- (\pi_{i} - \alpha_{i})}$ of $(V^{\vee})_{\alpha - (\pi_{i} - \alpha_{i})}$ is nonzero, where $A_{\alpha}$ is a nonzero root vector in $\gfr_{\alpha}$.
        Otherwise, by the $\mathfrak{sl}_{2}$-representation theory, the $\mathfrak{sl}_{2}$-subalgebra $\gfr_{\alpha} \oplus \gfr_{-\alpha} \oplus [\gfr_{\alpha},\, \gfr_{-\alpha}]$ acts trivially on $(V^{\vee})_{- (\pi_{i} - \alpha_{i})}$.
        This is a contradiction, as $\langle - (\pi_{i} - \alpha_{i})\,|\,\alpha\rangle<0$ and hence $[\gfr_{\alpha},\,\gfr_{-\alpha}]$ acts nontrivially on $(V^{\vee})_{- (\pi_{i} - \alpha_{i})}$.
        Now since
        \begin{align*}
            A_{-\alpha}.(A_{\alpha}.(V^{\vee})_{- (\pi_{i} - \alpha_{i})}) &= [A_{-\alpha},\, A_{\alpha}].(V^{\vee})_{- (\pi_{i} - \alpha_{i})} + A_{\alpha}.(A_{-\alpha}.(V^{\vee})_{- (\pi_{i} - \alpha_{i})}) \\
            &= [A_{-\alpha},\, A_{\alpha}].(V^{\vee})_{- (\pi_{i} - \alpha_{i})} \not=0,
        \end{align*}
        we conclude that $A_{-\alpha}.(V^{\vee})_{\alpha - (\pi_{i} - \alpha_{i})} \not=0$.
    \end{proof}

    Now we choose $A_{a}$ for $1 \le a \le k_{i}+2$ and $w_{b}$ for $1 \le b \le \dim V$ as follows.
    Choose a nonzero root vector $A_{1} \in \gfr_{\alpha_{i}}$, and $A_{2} \in \Lie(T)$ such that $A_{2} \in \ker(-\pi_{i}) \setminus \ker(-(\pi_{i}-\alpha_{i}))$ (which is nonempty since $r \ge 2$).
    For $\alpha \in R^{+}_{i}$, choose a nonzero root vector $A_{-\alpha} \in \gfr_{-\alpha}$. 
    Together with $A_1$ and $A_2$, these form $k_{i}+2$ elements in $\gfr$, which will be our choice of $A_{a}$: the elements of $\{A_{\alpha}\}_{\alpha \in R^{+}_{i}} \setminus \{A_{1},\,A_{2}\}$ will be indexed below.
    
    Next, for each $\alpha \in R^{+}_{i}$, choose nonzero $w^{\alpha} \in (V^{\vee})_{\alpha - (\pi_{i}-\alpha_{i})}$ such that $A_{-\alpha}.w^{\alpha} \not=0$ (which exists by Claim~\ref{claim: prop: hom F1 then good basis}).
    Then choose a basis $\Wcal_{\alpha - (\pi_{i}-\alpha_{i})}$ of $(V^{\vee})_{\alpha - (\pi_{i}-\alpha_{i})}$ such that $\Wcal_{\alpha - (\pi_{i}-\alpha_{i})}$ contains $w^{\alpha}$, and $\Wcal_{\alpha - (\pi_{i}-\alpha_{i})} \setminus \{w^{\alpha}\}$ is a basis of $\ker(A_{-\alpha}.(-):(V^{\vee})_{\alpha - (\pi_{i}-\alpha_{i})} \rightarrow (V^{\vee})_{- (\pi_{i}-\alpha_{i})})$.
    For weights $\pi' \in W(V^{\vee})$ not of the form $\alpha - (\pi_{i}-\alpha_{i})$, choose any basis $\Wcal_{\pi'}$ of $(V^{\vee})_{\pi'}$.
    Then define $\Wcal$ to be the union $\bigcup_{\pi' \in W(V^{\vee})}\Wcal_{\pi'}$: $\Wcal$ is a basis of $V^{\vee}$ consisting of $T$-weight vectors.
    Observe that $\Wcal_{-\pi_{i}}$ and $\Wcal_{-(\pi_{i}-\alpha_{i})}$ consist of single vectors, and let us write $\Wcal_{-\pi_{i}} = \{w_{1}\}$ and $\Wcal_{-(\pi_{i}-\alpha_{i})} = \{w_{2}\}$.
    
    Finally, $A_{a}$ for $3 \le a \le k_{i}+2$ and $w_{b}$ for $3 \le b \le \dim V$ are defined as follows:
    \begin{itemize}
        \item Choose any indexing $\{A_{-\alpha}\}_{\alpha \in R^{+}_{i}} = \{A_{3},\ldots,\,A_{k_{i}+2}\}$, that is, for each $a \in \{3,\,\ldots,\,k_{i}+2\}$, put $A_{a} = A_{-\alpha}$ for a unique $\alpha \in R^{+}_{i}$.
        In this case, we also put $w_{a} = w^{\alpha}$.
        \item Choose any indexing $\Wcal \setminus \{w_{1},\,\ldots,\,w_{k_{i}+2}\} = \{w_{k_{i}+3},\, \ldots,\, w_{\dim V}\}$.
    \end{itemize}

    We assert that the quadruple $(V^{\vee},\, \Ann(p),\, \Ann(l),\, \im(G \rightarrow \GL(V^{\vee})))$ satisfies the property (P$_{k_i+2}$) for our choice of $A_{a}$ and $w_{b}$.
    First, the condition (\ref{defn: property Pk: item 1}) in Definition~\ref{defn: property Pk} is automatic.
    To check the conditions (\ref{defn: property Pk: item 2}) and (\ref{defn: property Pk: item 3}), observe that
    \[
        k_{i}+2 \le c_{1}(X_{i}) \le \dim X_{i} + 1 \le \dim V
    \]
    where the first inequality is from Corollary~\ref{coro: c1 inequality} and the second inequality is from the Kobayashi--Ochiai theorem \cite[Corollary of Theorem~1.1]{KO73}, and thus $\min(k_{i}+2,\,\dim V) = k_{i}+2$.
    Note that $A_{1}.w_{1}$ is an element of $(V^{\vee})_{-(\pi_{i}-\alpha_{i})} \setminus \{0\} (\subset \Ann(p)\setminus \Ann(l))$ and $A_{1}.w_{b}$ for $b \ge 2$ is either zero or a $T$-weight vector of weight not in $\{-\pi_{i},\, -(\pi_{i}-\alpha_{i})\}$, and hence contained in $\Ann(l)$.
    Next, since $A_{2} \in \Lie(T)$, we see that $A_{2}.w_{b}$ is either zero or a weight vector of same weight with $w_{b}$, and by the choice of $A_{2}$, we have $A_{2}.w_{1} = 0$ while $A_{2}.w_{2} \not=0$.
    In particular, $A_{2}.w_{2} \in \Ann(p) \setminus \Ann(l)$ and $A_{2}.w_{b} \in \Ann(l)$ for $b \not=2$.
    Finally, for $3 \le a\le k_{i}+2$, write $A_{a} = A_{-\alpha}$.
    By Claim~\ref{claim: prop: hom F1 then good basis}, $A_{a}.w_{a}$ is an element of $(V^{\vee})_{-(\pi_{i}-\alpha_{i})} \setminus \{0\} \subset \Ann(p) \setminus \Ann(l)$.
    For $b \not= a$, there are two possibilities: either the $T$-weight of $w_{b}$ is not $\alpha - (\pi_{i}-\alpha_{i})$, or $w_{b}$ is of weight $\alpha - (\pi_{i}-\alpha_{i})$ but $A_{a}.w_{b} = 0$.
    In the former, again by Claim~\ref{claim: prop: hom F1 then good basis}, $A_{a}.w_{b} \in \Ann(l)$.
    Therefore whenever $b \not= a$, we have $A_{a}.w_{b} \in \Ann(l)$.
    This completes the proof.
\end{proof}

To prove the converse (that is, (\ref{thm: good basis relative to a line:item 2}) implies (\ref{thm: good basis relative to a line:item 1}) in Theorem~\ref{thm: good basis relative to a line}), we shall use the following lemma.

\begin{lemma} \label{lem: dim bound}
    Let $W$ be a vector space, $W'$ a hyperplane in $W$, and $H < GL(W)$ a closed subgroup. Let $k$ be a positive integer with $k \le \dim W'$.
    Then the following are equivalent:
    \begin{enumerate}
        \item There exist $A_{1},\,\ldots,\,A_{k} \in \Lie(H)$ and a basis $\{w_{1},\ldots,\,w_{\dim W'}\}$ of $W'$ such that $A_{a}.w_{a} \not\in W'$ for all $a \in \{1,\ldots,\,k\}$ but $A_{a}.w_{b} \in W'$ for any $a \in \{1,\,\ldots,\,k\}$ and $b \in \{1,\,\ldots,\,\dim W'\}$ with $a\not= b$.
        \item $k \le \dim H.[W']$ where $H.[W']$ is the $H$-orbit containing $[W']$ in $\PP(W)$.
        Here, the $H$-action is given via the morphism $H \hookrightarrow GL(W) \rightarrow GL(W^{\vee})$.
    \end{enumerate}
\end{lemma}

\begin{proof}
    Consider the natural morphisms
    \[
        \Lie(H) \twoheadrightarrow T_{H.[W'],\,[W']} \subset T_{\PP(W),\,[W']} \simeq \Hom(W',\, W/W').
    \]
    For $A \in \Lie(H)$, we denote by $\varphi_{A} : W' \rightarrow W/W'$ its image in $\Hom(W',\, W/W')$.
    Then we have
    \[
        \varphi_{A}(w) = A.w \mod W', \quad \forall w \in W',
    \]
    and $\varphi_{A} = 0$ if and only if $A \in \Lie (\Stab_{H}(W'))$.
    Under this notation, the statement follows from the following Claim~\ref{claim:lem: dim bound}.
\end{proof}

\begin{claim}\label{claim:lem: dim bound}
    Let $A_{1},\ldots,\,A_{k}$ be elements of $\Lie(H)$.
    Then the following are equivalent:
    \begin{enumerate}
        \item\label{claim:lem: dim bound:item1} There exists a basis $\{w_{1},\ldots,\,w_{\dim W'}\}$ of $W'$ such that $A_{a}.w_{a} \not\in W'$ for all $a \in \{1,\,\ldots,\,k\}$ but $A_{a}.w_{b} \in W'$ for any $a \in \{1,\,\ldots,\,k\}$ and $b \in \{1,\,\ldots,\,\dim W'\}$ with $a\not= b$.
        \item\label{claim:lem: dim bound:item2} $\{\varphi_{A_{1}}, \,\ldots,\, \varphi_{A_{k}}\}$ is linearly independent in $\Hom(W',\, W/W')$.
    \end{enumerate}
\end{claim}
\begin{proof}
    (\ref{claim:lem: dim bound:item1})$\Rightarrow$(\ref{claim:lem: dim bound:item2}): The condition (\ref{claim:lem: dim bound:item1}) implies that $\varphi_{A_{a}}(w_{b}) \not=0$ if and only if $a=b$.
    In particular, $\{\varphi_{A_{1}}, \,\ldots,\, \varphi_{A_{k}}\}$ is linearly independent.
    
    (\ref{claim:lem: dim bound:item2})$\Rightarrow$(\ref{claim:lem: dim bound:item1}): Assume that $\{\varphi_{A_{1}}, \,\ldots,\, \varphi_{A_{k}}\}$ is linearly independent.
    Since $\dim W/W' = 1$, $\ker \varphi_{A_{i}}$ is a hyperplane in $W'$.
    Furthermore, the linear independence of $\{\varphi_{A_{1}}, \,\ldots,\, \varphi_{A_{k}}\}$ implies that for any subset $\Acal \subset \{1,\ldots,\,k\}$, $\bigcap_{a \in \Acal} \ker \varphi_{A_{a}}$ is of codimension $|\Acal|$ in $W'$.
    Now choose
    \[
        w_{a} \in \left( \bigcap_{l\in\{1,\ldots,\,k\} \setminus \{a\}} \ker \varphi_{A_{l}} \right) \setminus \left( \bigcap_{l\in\{1,\ldots,\,k\}} \ker \varphi_{A_{l}} \right) \quad \forall a \in\{1,\ldots,\, k\},
    \]
    and, if $k<\dim W'$, choose a basis
    \[
        \{w_{k+1},\,\ldots,\, w_{\dim W'}\} \subset \bigcap_{l=1}^{k} \ker \varphi_{A_{l}}.
    \]
    Then $\{w_{1},\,\ldots,\,w_{\dim W'}\}$ is a basis of $W'$ satisfying the condition (\ref{claim:lem: dim bound:item1}).
\end{proof}

\begin{corollary} \label{coro: lem: dim bound}
    Let $W_{1}$ be a vector space of dimension at least $3$.
    Let $W_{2}$ be a hyperplane in $W_{1}$, and let $W_{3}$ be a hyperplane in $W_{2}$.
    Let $H < GL(W_{1})$ be a closed subgroup.
    For a positive integer $k \le \dim W_{1}$, if the quadruple $(W_{1}, \, W_{2},\, W_{3},\, H)$ satisfies the property (P$_{k}$), then
    \[
        k-2\le \dim \frac{\Stab_{H}(W_{2})}{\Stab_{H}(W_{2}) \cap \Stab_{H}(W_{3})}.
    \]
\end{corollary}
\begin{proof}
    We may assume that $k \ge 3$ (otherwise the inequality is trivial).

    Assume that the quadruple $(W_{1}, \, W_{2},\, W_{3},\, H)$ satisfies the property (P$_{k}$).
    Let $\{A_{a}\}$ and $\{w_{b}\}$ be as in Definition~\ref{defn: property Pk}.
    Then each $A_{a}$ is contained in $\Lie(\Stab_{H}(W_{2}))$, and hence the statement follows from Lemma~\ref{lem: dim bound}: put $W_{2}$, $W_{3}$, $\Stab_{H}(W_{2})$, $\{A_{3},\ldots,\,A_{k}\}$ and $\{w_{3},\ldots,\,w_{\dim W_{1}}\}$ in place of $W$, $W'$, $H$, $\{A_{1},\ldots,\,A_{k}\}$ and $\{w_{1},\ldots,\,w_{\dim W'}\}$, respectively.
\end{proof}

\begin{corollary} \label{coro:coro: lem: dim bound}
    Let $W$ be a vector space and $X' \subset \Pbf(W)$ a smooth projective variety.
    Let $H < GL(W)$ be a closed subgroup such that $X'$ is $H$-invariant.
    For a general point $p$ of $X'$, let $l$ be a line on $X'$ passing through $p$.
    If the quadruple $(W^{\vee},\, \Ann(p),\, \Ann(l),\, \im(H\rightarrow \GL(W^{\vee}))$ satisfies the property (P$_{\deg_{l}K_{X'}^{-1}}$), then the $\Stab_{H}(p)$-orbit $\Stab_{H}(p).[T_{l,\,p}]$ is open in $F_{1}(X',\,p)$.
\end{corollary}
\begin{proof}
    Denote by $\dim_{[T_{l,\,p}]} F_{1}(X',\,p)$ the dimension of $F_{1}(X',\,p)$ at the point $[T_{l,\,p}]$.
    Recall that by the genericity of $p$, we have $\dim_{[T_{l,\,p}]} F_{1}(X',\,p) =  \deg_{l}K_{X'}^{-1} - 2$ (cf. \cite[Theorem~II.1.7]{Kollarbook} or \cite[Theorem~1.3]{VMRT}).
    Observe that $\deg_{l}K_{X'}^{-1} - 2 < \dim X' < \dim W$, and so $\deg_{l} K_{X'}^{-1} \le \dim W$.
    Hence by Corollary~\ref{coro: lem: dim bound}, we have
    \begin{equation} \label{eqn1:coro:coro: lem: dim bound}
        \deg_{l}K_{X'}^{-1} - 2 \le \dim \frac{\Stab_{H}(\Ann(p))}{\Stab_{H}(\Ann(p)) \cap \Stab_{H}(\Ann(l))} = \dim \frac{\Stab_{H}(p)}{\Stab_{H}(p) \cap \Stab_{H}(l)}.
    \end{equation}
    Note that the homogeneous space $\frac{\Stab_{H}(p)}{\Stab_{H}(p) \cap \Stab_{H}(l)}$ is isomorphic to the $\Stab_{H}(p)$-orbit of $[T_{l,\,p}]$ in $F_{1}(X',\,p)$, and thus we have
    \begin{equation}\label{eqn2:coro:coro: lem: dim bound}
        \dim \frac{\Stab_{H}(p)}{\Stab_{H}(p) \cap \Stab_{H}(l)} = \dim \Stab_{H}(p).[l] \le \dim_{[T_{l,\,p}]} F_{1}(X',\,p) =  \deg_{l}K_{X'}^{-1} - 2.
    \end{equation}
    Combining the inequalities (\ref{eqn1:coro:coro: lem: dim bound}) and (\ref{eqn2:coro:coro: lem: dim bound}), we get the equality, and hence the statement. \qedhere
\end{proof}

\begin{proof}[Proof of Theorem~\ref{thm: good basis relative to a line}.]
    \
    \begin{itemize}
        \item[(\ref{thm: good basis relative to a line:item 1})$\Rightarrow$(\ref{thm: good basis relative to a line:item 2})] Suppose that $\alpha_{i}$ is a long simple root.
        Then by Proposition~\ref{prop: hom F1 then good basis} and Corollary~\ref{coro: c1 inequality}, a quadruple $(V^{\vee},\, \Ann(p),\, \Ann(l),\, \im(G \rightarrow \GL(V^{\vee})))$ satisfies the property (P$_{c_{1}(X)}$) for some point $p \in X$ and some line $l \subset X$ passing through $p$.
        Since $X$ is $G$-homogeneous and $l$ is $\Stab_{G}(l)$-homogeneous (cf. Theorem~\ref{thm: Landsberg-Manivel}), for any $p' \in X$ and a line $l' \subset X$ passing through $p'$, there is $g \in G$ such that $g.l = l'$ and $g.p = p'$.
        It implies that $(V^{\vee},\, \Ann(p'),\, \Ann(l'),\, \im(G \rightarrow \GL(V^{\vee})))$ satisfies the property (P$_{c_{1}(X)}$), and hence the statement follows from Remark~\ref{remark: Pk iff good basis}.

        \item[(\ref{thm: good basis relative to a line:item 2})$\Rightarrow$(\ref{thm: good basis relative to a line:item 1})] Suppose that the quadruple $(V^{\vee},\, \Ann(p),\, \Ann(l),\, \im(G \rightarrow \GL(V^{\vee})))$ satisfies the property (P$_{c_{1}(X)}$) for any $p \in X$ and any line $l \subset X$ containing $p$ (cf. Remark~\ref{remark: Pk iff good basis}).
        By Corollary~\ref{coro:coro: lem: dim bound}, in $F_{1}(X,\,p)$, the $\Stab_{G_{X}}(p)$-orbit $\Stab_{G_{X}}(p).[l]$ is open.
        Since $l$ is arbitrary and $F_{1}(X,\,p)$ is irreducible (cf. Theorem~\ref{thm: Landsberg-Manivel}), it means that $F_{1}(X,\,p)$ is $\Stab_{G}(p)$-homogeneous, which in turn implies that $F_{1}(X)$ is $G$-homogeneous.
        By Theorem~\ref{thm: Landsberg-Manivel}, $\alpha_{i}$ is a long root. \qedhere
    \end{itemize}
\end{proof}

\section{Hyperbolicity results} \label{sec: hyperbolicity results}

\subsection{Setup} \label{subsec: setup}

We work in Setup~\ref{setup:G/P}.
Recall that $S$ is Demailly hyperbolic if $d > n+c_1(X)-3$ by Theorem~\ref{thm: Mioranci result}.
Throughout this section, we work under the following additional assumptions:

\begin{assumption}\label{assumption: deg-genus bound}
    We have the following:
    \begin{itemize}
        \item $n \ge 5$;
        \item $d = n+c_{1}(X)-3$; and
        \item $Y$ is a smooth projective curve and $f : Y \rightarrow S$ is a morphism that is birational onto the image, satisfying the inequality 
    \begin{equation}\label{eqn: deg-genus bound}
        2g(Y)-2 < \frac{1}{d} \deg_Y f^{\ast} \Ocal_X(1).
    \end{equation}
    \end{itemize}
\end{assumption}

Denote by $X \subset \Pbf(V)$ the minimal embedding.
Recall also that under this assumption, $S$ does not contain lines in $\Pbf(V)$ by Theorem~\ref{thm: Mioranci result}.

Take a morphism $f:Y \to S$ from a smooth projective curve $Y$ that is birational onto its image.
Let $\Scal \subset X \times \mathbb{S}^d$ be the universal family of hypersurfaces, where $\mathbb{S}^d \coloneqq H^0(X,\, \Ocal_X(d))$.
Choose a component $\Hcal$ of the relative Hilbert scheme $\mathrm{Hilb}(\Scal/X)$ parametrizing the deformation of $f: Y \to S$, and let $\Ycal \to \Hcal$ be the universal family.
One can take a $(G \times \CC^{\times})$-invariant subvariety $U \subset \Hcal$ together with a $(G \times \CC^{\times})$-equivariant \'{e}tale map $U \to \mathbb{S}^d$ such that if we denote by $\Ycal_U$ and $\Scal_U$ the families induced from the base change, we obtain a generically injective map $i:\Ycal_U \to \Scal_U$ over $U$.
Since our hypersurface $S$ is very general, the map $f:Y \to S$ is realized as a fiber $i_F:Y_F \to S_F$ over a very general point $F \in U$.
From now on, we omit the base change notation.

Let $\mathrm{pr}_1:\Scal \to X$ and $\mathrm{pr}_2:\Scal \to U$ be the projection maps.
The \emph{vertical tangent sheaves} are the kernel distributions
\[
    T_{\Scal/X} \coloneqq \ker \left[ T_{\Scal} \xrightarrow{d\mathrm{pr}_1} \mathrm{pr}_1^{\ast}T_{X} \right], \qquad
    T_{\Ycal/X} \coloneqq \ker \left[ T_{\Ycal} \xrightarrow{d(\mathrm{pr}_1 \circ i)} i^{\ast}\mathrm{pr}_1^{\ast}T_{X} \right].
\]
Define the \emph{normal sheaves} by
\[
    N_{\Ycal/\Scal} \coloneqq i^{\ast}T_{\Scal}/T_{\Ycal}, \qquad
    N_{Y_F/S_F} \coloneqq i_F^{\ast}T_{S_F}/T_{Y_F}
\]
for $F \in U$.
Recall that for a globally generated line bundle $L$, its \emph{kernel bundle} $M_L$ is defined by
\[
    M_L \coloneqq \ker \left[ H^0(X,\, L) \otimes \Ocal_X \xrightarrow{\mathrm{ev}} L \right].
\]
For simplicity, we write $M_k \coloneqq M_{\Ocal_X(k)}$.

\begin{lemma}[{\cite[Proposition~2.1]{CR2023}}] \label{lem: variational method}
    In the above setting, we have
    \begin{enumerate}
        \item $T_{\Scal/X} \simeq \mathrm{pr}_1^{\ast} M_d$;
        \item $N_{\Ycal/\Scal}|_{Y_F} \simeq N_{Y_F/S_F}$ for general $F \in U$;
        \item there is an exact sequence
        \begin{equation} \label{eqn: ses for vertical tangent sheaves}
        \begin{tikzcd}
            0 \arrow[r] & T_{\Ycal/X} \arrow[r] & i^{\ast} T_{\Scal/X} \arrow[r] & N_{\Ycal/\Scal} \arrow[r] & 0.
        \end{tikzcd}
        \end{equation}
    \end{enumerate}
\end{lemma}

For general $F \in U$, the short exact sequence~(\ref{eqn: ses for vertical tangent sheaves}) restricts to
\[
\begin{tikzcd}
    0 \arrow[r] & T_{\Ycal/X}|_{Y_F} \arrow[r] & i_F^{\ast}M_d \arrow[r] & N_{Y_F/S_F} \arrow[r] & 0,
\end{tikzcd}
\]
and in particular we get a surjection $f^{\ast}M_d \twoheadrightarrow N_{Y/S}$.

\subsection{Multiplication maps} \label{subsec: multiplication maps}

For the later uses, write $\mathbb{S}_Z^k \coloneqq H^0(X,\, \Ocal_X(k) \otimes \Ical_Z)$ for an integer $k \geq 1$ and a closed subscheme $Z \subset X$.
By the projective normality of $\Ocal_X(1)$ (cf. Remark~\ref{rem: syzygy property}), the natural multiplication map $\mathbb{S}^{d-1} \otimes M_1 \to M_d$ is surjective.
Choose a minimal $s > 0$ such that $N_{Y/S}$ admits a generic surjection from the sum $f^{\ast}M_1^{\oplus s}$.
For general $p \in Y$, this reads as the multiplication map
\[
    m_{F_1, \dots, F_s, Y}: (\mathbb{S}_p^1)^{\oplus s} \rightarrow N_{Y/S}|_p = \frac{T_{\Scal/X}|_p}{T_{\Ycal/X}|_p} = \frac{\mathbb{S}_p^d}{T_{\Ycal/X}|_p},
\]
for general $F_1, \dots, F_s \in \mathbb{S}^{d-1}$.
Here we use the identification $T_{\Scal/X} \simeq \mathrm{pr}_1^{\ast} M_d$ (cf. Lemma~\ref{lem: variational method}).
Denote by $\gamma(s)$ the rank of $m_{F_1, \dots, F_s, Y}$ for general $F_1, \dots, F_s \in \mathbb{S}^{d-1}$, and let
\[
    s_Y \coloneqq \min \{ s: \gamma(s) = n-2 \}, \qquad
    s_Y' \coloneqq \min \{ s: \gamma(s+1) - \gamma(s) \leq 1 \}.
\]

\begin{lemma} \label{lem: numerical condition}
    We have $s_Y = n-2$ and $s_Y' = 0$.
\end{lemma}

\begin{proof}
    If $s_Y \leq n-4$, then $\deg_{Y} N_{Y/S} \geq -(n - 4) \deg Y$.
    Thus by the adjunction formula,
    \begin{align*}
        2g(Y)-2 &= \deg_Y K_Y = \deg_Y f^{\ast}K_S + \deg_Y N_{Y/S} \\
          &\geq (d-c_1(X)-(n - 4)) \deg Y \geq \deg Y.
    \end{align*}
    
    If $s_Y = n-3$, since $s_Y + s_Y' = n - 2$ and $n \geq 5$ (cf. Assumption~\ref{assumption: deg-genus bound}), we get
    \[
        1 = s_Y' < s_Y = n - 3.
    \]
    In particular, the image $Q$ of $\mu_{F_{s+1},Y,s_Y-1}:f^{\ast}M_1 \to N_{Y/S}/f^{\ast}M_1^{\oplus (s_Y-1)}$ has rank one.
    Recall from \cite[Proposition~3.1]{CR2019} that to a line bundle quotient $f^{\ast}M_1 \twoheadrightarrow Q$, one may associate a surface scroll $\Sigma \subset \Pbf(V)$ of degree
    \[
        \deg \Sigma = \deg Y + \deg_Y Q
    \]
    over $f(Y)$ in the following way: consider the diagram
    \begin{equation} \label{eqn: surface scroll}
    \begin{tikzcd}
        & 0 \arrow[d] & 0 \arrow[d] & & \\
        & K \arrow[r, equal] \arrow[d] & K \arrow[d] & & \\
        0 \arrow[r] & f^{\ast}M_1 \arrow[r] \arrow[d] & \mathbb{S}_1 \otimes \Ocal_Y \arrow[r] \arrow[d] & f^{\ast}\Ocal_X(1) \arrow[r] \arrow[d, equal] & 0 \\
        0 \arrow[r] & Q \arrow[r] \arrow[d] & \widetilde{Q} \arrow[r] \arrow[d] & f^{\ast}\Ocal_X(1) \arrow[r] & 0 \\
        & 0 & 0 & &
    \end{tikzcd}
    \end{equation}
    and $\Sigma \subset \Pbf(V)$ is the image of $\PP_Y(\widetilde{Q}) \subset \PP_Y(\mathbb{S}_1 \otimes \Ocal_Y) = \Pbf(V) \times Y$ under the first projection map.
    
    If $\Sigma \subset X$, then $\Sigma \not\subset S$ because $S$ does not contain any line by Theorem~\ref{thm: Mioranci result}.
    By Remark~\ref{rem: syzygy property}(2), there is a degree $d$ hypersurface $Z \subset \Pbf(V)$ with $S = X \cap Z$, so that $\Sigma \not\subset Z$.
    Hence we have
    \[
        \deg Y \leq \deg \Sigma \cap Z = d \deg \Sigma = d (\deg Y + \deg_Y Q),
    \]
    or $\deg_Y Q \geq (\frac{1}{d}-1) \deg Y$.
    This implies that
    \[
        \deg_Y N_{Y/S} \geq -(n - 4) \deg Y + \deg_Y Q \geq \left( n - 3 + \frac{1}{d} \right) \deg Y
    \]
    and $2g(Y) -2 \geq \frac{1}{d} \deg Y$, which contradicts to the Assumption~\ref{assumption: deg-genus bound}.

    If $\Sigma \not\subset X$, since $X \subset \Pbf(V)$ is defined by quadrics by Remark~\ref{rem: syzygy property}(1), there is a quadric $Z \subset \Pbf(V)$ such that $X \subset Z$ but $\Sigma \not\subset Z$.
    Similarly as above, we get $2g(Y)-2 \geq \frac{1}{2} \deg Y$.
    This is a contradiction, so $s_Y = n - 2$ and $s_Y' = 0$.
\end{proof}

The inequality $s_Y - s_Y' \geq 1$ implies, if we denote by
\[
    m_{F_{s+1},Y,s;p}: \mathbb{S}_p^1 \xrightarrow{F_{s+1} \cdot} \frac{\mathbb{S}_p^d}{T_{\Ycal/X}|_p + F_1 \cdot \mathbb{S}_p^1 + \dots + F_s \cdot \mathbb{S}_p^1}
\]
for general $F_1, \dots, F_s, F_{s+1} \in \mathbb{S}^{d-1}$ and general $p \in Y$, then $m_{F_{s+1},Y,s_{Y}';p}$ has rank one image.
Thus its kernel is the ideal of a line $l_{p,F} \subset \Pbf(V)$ passing through $p$, where $F \in U$ corresponds to the curve $Y$.
Moreover, such a line is unique and does not depend on the choice of $F$ by \cite[Lemma~3.2]{CR2004}.

By \cite[Proposition~4.6]{Abe2024}, the inequality $s_{Y}-s'_{Y} \ge 2$ implies that the associated line $l_{p,\,F}$ is contained in $X$.
Let us introduce another proof under Assumption~\ref{assumption: deg-genus bound}.

\begin{lemma}[{\cite[Proposition~4.6]{Abe2024}}] \label{lem: line is not misplaced}
    $l_{p,F} \subset X$ for general $(p,F) \in \Ycal$.
\end{lemma}

\begin{proof}
    Assume on the contrary that $l_{p,F} \not\subset X$ for general $(p,F) \in \Ycal$.
    Denote by
    \[
        \mu_{F_{s+1},Y,s}: f^{\ast}M_1 \xrightarrow{F_{s+1} \cdot} \frac{f^{\ast}M_d}{T_{\Ycal/X}|_Y + F_1 \cdot f^{\ast}M_1 + \dots + F_s \cdot f^{\ast}M_1}
    \]
    the multiplication map for general $F_1, \dots, F_s, F_{s+1} \in \mathbb{S}^{d-1}$, so $\mu_{F_{s+1},Y,s}|_p = m_{F_{s+1},Y,s;p}$ for general $p \in Y$.
    
    Denote by $Q$ the image of $\mu_{F_{s+1},Y,s}$, then $Q$ has rank one.
    Let $\Sigma\subset\Pbf(V)$ be the associated surface scroll.
    Then the ruling lines in $\Sigma$ are exactly $l_{p,F}$ for general $p \in Y$.
    Thus $\Sigma$ is not contained in $X$.
    Since $X$ is defined by quadrics in $\Pbf(V)$ (cf. Remark~\ref{rem: syzygy property}(1)), there is a quadric $Z \subset \Pbf(V)$ containing $X$ but not containing $\Sigma$.
    This gives rise to the inequality
    \[
        \deg Y \leq \deg (\Sigma \cap Z) = 2\deg \Sigma = 2(\deg Y + \deg_Y Q),
    \]
    or equivalently,
    \[
        \deg_Y Q \geq -\frac{1}{2} \deg Y.
    \]
    The global generation of $M_1(1) \simeq \bigwedge^{h^0(\Ocal_X(1))-2}M_1^{\vee}$ implies that
    \[
        \deg_Y N_{Y/S} \geq -s_Y' \cdot \deg Y - \frac{s_Y - s_Y'}{2} \cdot \deg Y
          = - \frac{s_Y + s_Y'}{2} \cdot \deg Y \geq -\frac{n-2}{2} \cdot \deg Y.
    \]
    Thus by the adjunction formula,
    \begin{align*}
        2g(Y) - 2 &= \deg_Y K_Y = \deg_Y f^{\ast}K_S + \deg_Y N_{Y/S} \\
          &\geq \left( d-c_1(X)-\frac{n-2}{2} \right) \deg Y
          \geq \frac{n-4}{2} \cdot \deg Y,
    \end{align*}
    which contradicts Equation (\ref{eqn: deg-genus bound}).
\end{proof}

Lemma~\ref{lem: line is not misplaced} yields a rational map $\phi: \Ycal \dashrightarrow F_1(X)$ sending a general point $(p,F) \in \Ycal$ to the associated line $[l_{p,F}] \in F_{1}(X)$.
In the sequel, we simply put $l \coloneqq l_{p,F}$.

\begin{proposition}[{\cite[Proposition~4.8(2)]{Abe2024}}] \label{prop: distribution is integrable}
    The distribution $T$ defined by
    \[
        T|_{(p,F)} \coloneqq T_{\Ycal/X}|_{(p,F)} \cap \mathbb{S}_l^d
    \]
    for general $(p,F) \in \Ycal$ is integrable and $\phi$ is constant along its leaves.
\end{proposition}

\subsection{Line contact for $\Ycal/X$} \label{sec: line contact}

From now on, we further assume that $\alpha_{i}$ is a long root of $G$, or equivalently, $F_{1}(X)$ is $G$-homogeneous (cf. Theorem~\ref{thm: Landsberg-Manivel}).

\begin{theorem} \label{thm: Y lies in osculation locus}
    If $\alpha_{i}$ is a long root, then the associated line $l$ meets the hypersurface $S_F$ to the order $d$ at $p$.
    In particular, the curve $f(Y)$ lies in the 1-osculation locus of $S$, i.e.,
    \[
        f(Y) \subset \Lambda_{d,F} \coloneqq \{ p \in S: \exists \text{line } l \subset X \text{ such that } l \cap S = d \cdot [p] \}.
    \]
\end{theorem}

\begin{proof}
    By Theorem~\ref{thm: good basis relative to a line}, one can choose coordinates $X_1, \dots, X_{\dim V}$ of the minimal embedding $X \hookrightarrow \Pbf(V)$ such that
    \begin{itemize}
        \item $p = \{ X_2 = \dots = X_{\dim V} = 0 \}$, $l = \{ X_3 = \dots = X_{\dim V} = 0 \}$;
        \item there exist $A_1, \dots, A_{c_1(X)} \in \mathfrak{g}$ such that for $a\in\{1,\dots,c_1(X)\}$ and $b\in\{ 1,\dots,\dim V\}$,
        \[
            A_a.X_b|_{l} = \delta_{ab} X_{2}|_{l}.
        \]
    \end{itemize}
    Since $\Ycal$ is $(G \times \CC^{\times})$-invariant, $T_{\Ycal}|_{(p,F)}$ contains the tangent space to the $(G \times \CC^{\times})$-orbit of $F \in T_{\Ycal}|_{(p,F)}$.
    In particular, we have $F, A_1.F, \dots, A_{c_1(X)}.F \in T_{\Ycal}|_{(p,F)}$.
    Moreover, they vanish at $p$ as polynomials of degree $d$, so they belong to $T_{\Ycal}|_{(p,F)} \cap H^0(X,\,\Ocal_{X}(d) \otimes \Ical_p) = T_{\Ycal/X}|_{(p,F)}$.

    Consider the restriction map $\rho:T_{\Ycal/X}|_{(p,F)} \to H^0(l,\, \Ocal_{X}(d)(-p))$.
    By Remark~\ref{rem: syzygy property}(2), the map $H^0(X,\,\Ocal_{X}(d) \otimes \Ical_p) \to H^0(l,\, \Ocal(d)(-p))$ is surjective, so the image $W$ of $\rho$ has dimension
    \[
        \dim W = d - \mathrm{codim}_{T_{\Scal/X}|_{(p,F)}} T_{\Ycal/X}|_{(p,F)}
          = d - (n-2) = c_1(X)-1.
    \]
    On the other hand, we have
    \[
        \rho(A_i.F) = \left. X_2 \frac{\partial F}{\partial X_i} \right|_{l} \in W.
    \]
    By Proposition~\ref{prop: distribution is integrable}, $l_{p,G}=l$ for any $G \in F+\mathbb{S}_l^d$, so $F$ is general in $F + \mathbb{S}_l^d$.
    Thus the $c_1(X)-2$ elements
    \[
        \left. X_2 \frac{\partial F}{\partial X_3} \right|_{l}, \dots, \left. X_2 \frac{\partial F}{\partial X_{c_1(X)}} \right|_{l}
    \]
    are linearly independent modulo the subspace
    \[
        K \coloneqq \left\langle F|_{l}, \left. X_2 \frac{\partial F}{\partial X_1} \right|_{l}, \left. X_2 \frac{\partial F}{\partial X_2} \right|_{l} \right\rangle.
    \]
    Hence $\dim K \leq \dim W - (c_1(X)-2) =  1$, which implies that $F|_{l}$ is a multiple of $X_2^d$.
\end{proof}

Next, we show that under Assumption~\ref{assumption: deg-genus bound}, $\Lambda_{d,F}$ is a curve of general type.

\begin{claim} \label{claim: 1-osculation locus is curve of general type}
    For general $F \in \mathbb{S}^d$, we have
    \begin{itemize}
        \item $\dim \Lambda_{d,F} = (n+c_1(X)-2)-d = 1$; and
        \item $\Lambda_{d,F}$ has a desingularization whose canonical line bundle is very ample.
    \end{itemize}
\end{claim}

\begin{proof}
We prove Claim~\ref{claim: 1-osculation locus is curve of general type} following the idea of \cite[Section~4]{Pacienza2003}.
Define the \textit{$d$-th osculation variety} by
\[
    \Delta_d \coloneqq \{ ([l], p, F) \in F_1(X) \times X \times \mathbb{S}^d : l \cap S_F \geq d \cdot [p] \}
\]
and denote by $\Delta_{d,F}$ the fiber over $F \in \mathbb{S}^d$.

\begin{claim} \label{claim: osculation locus birational}
    For the projection map $\pi_2:F_1(X) \times X \times \mathbb{S}^d \to X$, the restriction $\pi_2|_{\Delta_{d,F}}:\Delta_{d,F} \rightarrow \Lambda_{d,F}$ is birational for general $F \in \mathbb{S}^d$.
\end{claim}

\begin{proof}[Proof of Claim~\ref{claim: osculation locus birational}]
    Clearly $\pi_2(\Delta_{d,F}) = \Lambda_{d,F}$ by the definition.
    Consider
    \[
        \Dcal = \{ (p,F): \exists [l_1] \neq [l_2] \in F_1(X) \text{ such that } l_1 \cap S_F = l_2 \cap S_F = d \cdot [p] \} \subseteq \Scal.
    \]
    Since $S_F$ does not contain a line for general $F$, it suffices to prove that $\mathrm{codim}_{\Scal}\Dcal \geq n$.
    
    The space of tuples $(p, [l_1], [l_2])$ such that $l_1 \neq l_2$ and $l_1 \cap l_2 = p$ has dimension equal to $n + 2(c_1(X)-2)$, so the incidence variety
    \[
        I = \{ (p,F,[l_1],[l_2]): [l_1] \neq [l_2] \text{ and } l_1 \cap S_F = l_2 \cap S_F = d \cdot p \}
    \]
    has dimension
    \[
        \dim I = n + 2c_{1}(X) - 4 + \dim V - 2d.
    \]
    Hence
    \begin{align*}
        \mathrm{codim}_{\Scal}\Dcal &\geq \dim \Scal - \dim I \\
          &= (\dim V + n - 1) - (n + 2c_{1}(X) - 4 + \dim V - 2d) \\
          &= 2d - 2c_{1}(X) + 3 = 2n - 3 \geq n. \qedhere
    \end{align*}
\end{proof}

By \cite[Proof of Proposition~4.12 and Equation~(4.20)]{Abe2024}, $\Delta_d$ is a smooth, irreducible variety of dimension $(n + c_1(X) - 2) - d + \dim V$, whose canonical divisor is very ample.
Combined with Claim~\ref{claim: osculation locus birational}, this proves Claim~\ref{claim: 1-osculation locus is curve of general type}.
\end{proof}

\begin{proof}[Proof of Theorem~\ref{thm: main theorem}]
    Assume that $n\ge 5$, $\alpha_i$ is a long root, and $d\ge n+c_1(X)-3$.
    If $d > n+c_1(X)-3$, then $S$ is Demailly hyperbolic by Theorem~\ref{thm: Mioranci result}, so we may assume that $d=n+c_1(X)-3$.
    
    Let $f:Y \to S$ be a morphism from a smooth projective curve that is birational onto its image such that $\deg Y > d \cdot (2g(Y)-2)$.
    Theorem~\ref{thm: Y lies in osculation locus} then implies that the image $f(Y)$ lies in the 1-osculation locus $\Lambda_{d,F}$ of $S$.
    By Claim~\ref{claim: 1-osculation locus is curve of general type}, the curve $f(Y)$ is precisely the $1$-osculation locus $\Lambda_{d,\,F}$, which is a curve of genus at least $2$.
    This proves that $S$ is Demailly hyperbolic.
    
    For the Lang hyperbolicity when $n = 5$, note that \cite[Corollary~3.2]{Abe2024} already excludes subvarieties of dimension $k \ge 2$ that are not of general type.
    By the Demailly hyperbolicity, curves in $S$ have genus at least $2$, so the Lang hyperbolicity follows as well.
\end{proof}

\appendix
\section{Tables of rational homogeneous spaces of Picard number one} \label{section: Appendix}

Let $\gfr$ be a simple Lie algebra.
The simple roots $S = \{\alpha_{1},\,\ldots,\,\alpha_{r}\}$ of $\gfr$ are indexed as in \cite{bourbaki02}, and in this notation, the Dynkin diagram of $\gfr$ is given as Table~\ref{table:DynkinDiagram}.

\begin{table}[h]
    \centering
    \begin{tabular}{c|c}
        $\gfr$ & Dynkin diagram \\ \hline
        $A_{r}$ ($r \ge 1$) & \dynkin[edge length=.75cm, labels={1,2,r-1,r}] A{**.**} \\
        $B_{r}$ ($r \ge 2$) & \dynkin[edge length=.75cm, labels={1,2,r-1,r}] B{**.**} \\
        $C_{r}$ ($r \ge 3$) & \dynkin[edge length=.75cm, labels={1,2,r-1,r}] C{**.**} \\
        $D_{r}$ ($r \ge 4$) & \dynkin[edge length=.75cm, labels={1,2,r-2,r-1,r}] D{**.***} \\
        $E_{6}$ & \dynkin[edge length=.75cm, labels*={1,...,6}] E{6} \\
        $E_{7}$ & \dynkin[edge length=.75cm, labels*={1,...,7}] E{7} \\
        $E_{8}$ & \dynkin[edge length=.75cm, labels*={1,...,8}] E{8} \\
        $F_{4}$ & \dynkin[edge length=.75cm, labels={1,...,4}] F{4} \\
        $G_{2}$ & \dynkin[edge length=.75cm, labels={1,2}] G{2}
    \end{tabular}
    \caption{Dynkin diagrams of simple Lie algebras}
    \label{table:DynkinDiagram}
\end{table}

In Table~\ref{table:X=G/P}, we give a list of numerical information of $X = G/P \subset \Pbf(V_{i})$: $\dim X$, the Fano index $c_{1}(X)$, the value of $k_{i} = |R^{+}_{i}|$ where $R^{+}_{i} = \{\alpha \in R^{+} : \langle \pi_{i}\,|\,\alpha \rangle = 0,\, \langle \alpha\,|\,\alpha_{i} \rangle < 0\}$ (cf. Corollary~\ref{coro: c1 inequality} and Proposition~\ref{prop: hom F1 then good basis}), and $\dim F_{1}(X) (=\dim X + c_{1}(X) - 3)$. 
Recall the isomorphisms
\[
    C_{r}/P_{1} \simeq A_{2r-1}/P_{1}, \quad B_{r}/P_{r} \simeq D_{r+1}/P_{r+1}, \quad G_{2}/P_{1} \simeq B_{3}/P_{1},
\]
and thus in these cases, all values except for $k_{i}$ match.
In the last column of Table~\ref{table:X=G/P}, we mark the cases where $F_{1}(X)$ is not $\Aut^0(X)$-homogeneous.
All unmarked ones have $\Aut^0(X)$-homogeneous $F_{1}(X)$, and hence Theorem~\ref{thm: main theorem} applies (see also Theorem~\ref{thm: Landsberg-Manivel}).

For the values of $c_{1}(X_{i})$, we refer to \cite[Proposition, \S4.6]{Akbook} (notice, however, a typo in the case of $E_{7}/P_{2}$: in the notation of the proof of \cite[Proposition, \S4.6]{Akbook}, when $\gfr = E_{7}$, $c_{2} = p_{2}/q_{22}$ where $p_{2} = 49$ and $q_{22} = 7/2$, and thus $c_{2} = 14$, not $28$).

We also compute $k_{i}$, giving a proof of Corollary~\ref{coro: c1 inequality} (see Remark~\ref{rmk: classification free proof of c1 inequality} for a classification-free proof).
We will see $k_{i} + 2 = c_{1}(X)$ whenever $\alpha_{i}$ is long, so we record the value of $k_{i}+2$ in Table~\ref{table:X=G/P} only when $\alpha_{i}$ is short.
\begin{itemize}
    \item $\gfr = A_{r}$ and $1 \le i \le r$.
    Then $\alpha \in R^{+}_{i}$ is one of the following: 
    \[
        \alpha_{j} + \cdots + \alpha_{i-1} \ (j \le i-1), \quad \alpha_{i+1} + \cdots + \alpha_{j} \ (j \ge i+1).
    \]
    Thus $k_{i} = r-1$.

    \item $\gfr = B_{r}$ and $1 \le i \le r$.
    Then $\alpha \in R^{+}_{i}$ is one of the following: If $i < r$, then 
    \[
        \alpha_{j} + \cdots \alpha_{i-1} \ (j \le i-1), \quad \alpha_{i+1} + \cdots + \alpha_{j} \ (j \ge i+1),
    \]
    \[
        \alpha_{i+1} + \cdots + \alpha_{j} + 2 \alpha_{j+1} + \cdots + 2 \alpha_{r} \ (i+1 \le j < r),
    \]
    and thus $k_{i} = 2r-i-2$.
    If $i = r$, then
    \[
        \alpha_{j} + \cdots \alpha_{r-1} \ (j \le r-1)
    \]
    and thus $k_{r} = r-1$.

    \item $\gfr = C_{r}$ and $1 \le i \le r$.
    Then $\alpha \in R^{+}_{i}$ is one of the following: 
    If $i < r$, then
    \[
        \alpha_{j} + \cdots \alpha_{i-1} \ (j \le i-1), \quad \alpha_{i+1} + \cdots + \alpha_{j} \ (j \ge i+1),
    \]
    \[
        \alpha_{i+1} + \cdots + \alpha_{j} + 2 \alpha_{j+1} + \cdots + 2\alpha_{r-1}+ \alpha_{r} \ (i \le j < r-1),
    \]
    and thus $k_{i} = 2r-i-2$.
    If $i = r$, then
    \[
        \alpha_{j} + \cdots \alpha_{r-1} \ (j \le r-1),
    \]
    and thus $k_{r} = r-1$.

    \item $\gfr = D_{r}$ and $1 \le i \le r$.
    Then $\alpha \in R^{+}_{i}$ is one of the following: 
    If $i < r-2$, then
    \[
        \alpha_{j} + \cdots \alpha_{i-1} \ (j \le i-1), \quad \alpha_{i+1} + \cdots + \alpha_{j} \ (i+1\le j \le r), \quad \alpha_{i+1} + \cdots + \alpha_{r-2} + \alpha_{r},
    \]
    \[
        \alpha_{i+1} + \cdots + \alpha_{j} + 2 \alpha_{j+1} + \cdots + 2\alpha_{r-2}+ \alpha_{r-1} + \alpha_{r} \ (i+1 \le j < r-2),
    \]
    and thus $k_{i} = 2r-i-3$.
    If $i = r-2$, then
    \[
        \alpha_{j} + \cdots +\alpha_{r-3} \ (j \le r-3), \quad \alpha_{r-1}, \quad \alpha_{r},
    \]
    and thus $k_{r-2} = r-1$.
    If $i \in \{r-1,\,r\}$, then for $i' \in \{r-1,\,r\} \setminus \{i\}$,
    \[
        \alpha_{j} + \cdots \alpha_{r-2} \ (j \le r-2), \quad \alpha_{j} + \cdots + \alpha_{r-2} + \alpha_{i'} \ (j \le r-2),
    \]
    and thus $k_{r} = 2r-4$.

    \item Let $\gfr$ be of exceptional type.
    We compute $k_{i}$ for $\alpha_{i}$ short, and the other cases are left to readers: in the remaining cases a similar computation works, and we always have $k_{i} = c_{1}(X)-2$.

    $\gfr = F_{4}$. If $i = 3$, then $\alpha \in R^{+}_{i}$ is a positive root spanned by $\alpha_{1}$, $\alpha_{2}$, and $\alpha_{4}$, which is different from $\alpha_{1}$. 
    Thus $\alpha$ is one of $\alpha_{2}$, $\alpha_{1} + \alpha_{2}$ and $\alpha_{3}$, and hence $k_{3} = 3$.
    If $i = 4$, then $\alpha$ is a positive root spanned by $\alpha_{1}$, $\alpha_{2}$ and $\alpha_{3}$, not spanned by $\alpha_{1}$ and $\alpha_{2}$.
    Thus $\alpha$ is one of
    \[
        \alpha_{j} + \cdots + \alpha_{3} \ (j \le 3), \quad 2 \alpha_{2} + \alpha_{3}, \quad \alpha_{1} + 2 \alpha_{2} + \alpha_{3}, \quad 2\alpha_{1} + 2 \alpha_{2} + \alpha_{3},
    \]
    and so $k_{4} = 6$.

    $\gfr = G_{2}$. If $i=1$, then the only $\alpha \in R^{+}_{i}$ is $\alpha_{2}$. 
    Thus $k_{1} = 1$.
    
\end{itemize}

\newpage
\begin{table}[h]
    \centering
    \hspace*{-.15\textwidth}
    \begin{tabular}{c|c|c|c|c|c|c}
        $\gfr$ & $i$ & $\dim X$ & $c_{1}(X)$ & $k_{i} + 2$ & $\dim F_{1}(X)$ & Is $F_{1}(X)$ $\Aut^0(X)$-hom.? \\ \hline \hline
        $A_{r}$ ($r \ge 1$) & $i \in \{1,\,\ldots,\,r\}$ & $i(r+1-i)$ & $r+1$ & & $i(r+1-i) + r-2$ \\ \hline
        $B_{r}$ ($r \ge 2$) & $i \in \{1,\,\ldots,\,r-1\}$ & $\frac{i(4r-3i+1)}{2}$ & $2r-i$ & & $\frac{i(4r-3i-1)}{2} + 2r-3$ \\ \cline{2-7}
        & $i=r$ (short) & $\frac{r(r+1)}{2}$ & $2r$ & $r+1$ & $\frac{(r-1)(r+6)}{2}$ \\
        \hline
        $C_{r}$ ($r \ge 3$) & $i =1$ (short) & $2r-1$ & $2r$ & $2r-1$ & $4r-4$ \\ \cline{2-7}
        & $i \in \{2,\,\ldots,\,r-1\}$ (short) & $\frac{i(4r-3i+1)}{2}$ & $2r-i+1$ & $2r-i$ & $\frac{i(4r-3i-1)}{2} + 2r-2$ & No \\ \cline{2-7}
        & $i = r$ & $\frac{r(r+1)}{2}$ & $r+1$ & & $\frac{(r-1)(r+4)}{2}$ \\ \hline
        $D_{r}$ ($r \ge 4$) & $i \in \{1,\,\ldots,\,r-2\}$ & $\frac{i(4r-3i-1)}{2}$ & $2r-i-1$ & & $\frac{i(4r-3i-3)}{2} + 2r-4$ \\ \cline{2-7}
        & $i \in \{r-1,\,r\}$ & $\frac{r(r-1)}{2}$ & $2r-2$ & & $\frac{(r-2)(r+5)}{2}$ \\ \hline
        $E_{6}$ & $1$ & $16$ & $12$ & & $25$ \\ \cline{2-7}
        & $2$ & $21$ & $11$ & & $29$ \\ \cline{2-7}
        & $3$ & $25$ & $9$ & & $31$ \\ \cline{2-7}
        & $4$ & $29$ & $7$ & & $33$ \\ \cline{2-7}
        & $5$ & $25$ & $9$ & & $31$ \\ \cline{2-7}
        & $6$ & $16$ & $12$ & & $25$ \\ \hline
        $E_{7}$ & $1$ & $33$ & $17$ & & $47$ \\ \cline{2-7}
        & $2$ & $42$ & $14$ & & $53$ \\ \cline{2-7}
        & $3$ & $47$ & $11$ & & $55$ \\ \cline{2-7}
        & $4$ & $53$ & $8$ & & $58$ \\ \cline{2-7}
        & $5$ & $50$ & $10$ & & $57$ \\ \cline{2-7}
        & $6$ & $42$ & $13$ & & $52$ \\ \cline{2-7}
        & $7$ & $27$ & $18$ & & $42$ \\ \hline
        $E_{8}$ & $1$ & $78$ & $23$ & & $98$ \\ \cline{2-7}
        & $2$ & $92$ & $17$ & & $106$ \\ \cline{2-7}
        & $3$ & $98$ & $13$ & & $108$ \\ \cline{2-7}
        & $4$ & $106$ & $9$ & & $112$ \\ \cline{2-7}
        & $5$ & $104$ & $11$ & & $112$ \\ \cline{2-7}
        & $6$ & $97$ & $14$ & & $108$ \\ \cline{2-7}
        & $7$ & $83$ & $19$ & & $99$ \\ \cline{2-7}
        & $8$ & $57$ & $29$ & & $83$ \\ \hline
        $F_{4}$ & $1$ & $15$ & $8$ & & $20$ \\ \cline{2-7}
        & $2$ & $20$ & $5$ & & $22$ \\  \cline{2-7}
        & $3$ (short) & $20$ & $7$ & $5$ & $24$ & No \\ \cline{2-7}
        & $4$ (short) & $15$ & $11$ & $8$ & $23$ & No \\ \hline
        $G_{2}$ & $1$ (short) & $5$ & $5$ & $3$ & $7$ \\ \cline{2-7}
        & $2$ & $5$ & $3$ & & $5$
    \end{tabular}
    \caption{Numerical information of $X = G/P$ associated to $\alpha_{i}$.}
    \label{table:X=G/P}
\end{table}

\end{document}